\documentclass[12pt,reqno]{amsart}   	
\usepackage[letterpaper, margin=1in]{geometry}
\usepackage{amssymb}
\usepackage{amsmath}
\usepackage{amsfonts}
\usepackage[utf8]{inputenc}
\usepackage{amsthm}
\usepackage{tikz-cd}
\usepackage{array}

\newtheorem{thm}{Theorem}[section]
\newtheorem{lemma}[thm]{Lemma}
\newtheorem{df}[thm]{Definition}
\newtheorem{prop}[thm]{Proposition}

\newtheorem{cor}[thm]{Corollary}

\newtheorem{prob}[thm]{Problem}

\newtheoremstyle{remark}
    {\dimexpr\topsep/2\relax} 
    {\dimexpr\topsep/2\relax} 
    {}          
    {}          
    {\bfseries} 
    {.}         
    {.5em}      
    {}          

\theoremstyle{remark}
\newtheorem{remark}[thm]{Remark}
\newcommand{\RR}{\mathcal{R}}
\newcommand{\Z}{\mathbb{Z}}

\newcommand{\R}{\mathbb{R}}
\newcommand{\Q}{\mathbb{Q}}

\newcommand{\OO}{\mathcal{O}}

\title[Higher Pythagoras numbers]{Higher Pythagoras numbers of univariate polynomial rings and real affine curves}
\author{Tomasz  Kowalczyk}
\date{}

\begin{document}

\keywords{}
\subjclass[2020]{}
\maketitle

\begin{abstract}
For every formally real field \(K\) and every integer \(d\ge2\), we prove that the Higher Pythagoras numbers \(p_{2d}(K[x])\) are infinite. For a geometrically integral affine curve \(C\) over \(\R\) with a smooth real point, we prove that \(p_{2d}(\R[C])<\infty\) if and only if \(C\) is virtually compact.
\end{abstract}

\section*{Introduction}
We study sums of even powers in \(K[x]\), where \(K\) is a formally real field, and in the coordinate rings of real affine curves. Throughout, rings are commutative with identity. Let us start with a definition. Let $A$ be a commutative ring with identity and $d$ be a positive integer.

 \begin{df}
We define the $2d$-Pythagoras number of $A$, denoted by $p_{2d}(A)$, as the smallest positive integer $g$ such that any element which is a sum of $2d$th powers can be written as a sum of at most $g$ $2d$th powers. If such number does not exist, we put $p_{2d}(A)=\infty$.
\end{df}

The topic of $2$-Pythagoras number is classical,  Quite a lot is known in various cases of rings and fields. Let us mention just a few \cite{bz2024, benoist2025,bk2024,cldr1982,clpr1996, dghmy2026, dombek2025, KalaEtAlArithmeticOfCubic2025, krs2022,  ky2023,pop2023,scheiderer2001}

The computation of higher Pythagoras numbers is a  much more delicate problem. For continuous real-valued functions, every nonnegative function has a continuous \(2d\)-th root. For many other rings, even the finiteness of the higher Pythagoras numbers remains open. Let us mention some papers in this topic \cite{AnthonyEtAlWaringNumbers2026,bk2023,bk2024, kgb2026,km2024,kv2023}

 It is an easy exercise to show that $p_2(\R[x])=2$, but it was a much more involved construction, to show that $p_{2}(\R[x_1,x_2,\dots, x_n])=\infty$ (see \cite{cldr1982}) for $n\geq 2$. In the aforementioned paper, Choi, Dai, Lam and Reznick posed a problem (Problem 8) to compute the values of 
$$p_{2d}(\R[x_1,x_2,\dots, x_n]).$$
In particular, what is the value of $p_4(\R[x])$ as the seemingly simplest non quadratic case. Together with Vill \cite{kv2023}, the author proved that 
$$p_{2d}(\R[x_1,x_2,\dots, x_n])=\infty$$
provided that $n \geq 2$ and $d \geq 1$. The following theorem settles the remaining univariate case, posed explicitly \cite[Question 5.1]{kv2023}

\begin{thm}
    Let $K$ be a formally real field and $d \geq 2 $ be a positive integer. Then $p_{2d}(K[x])=\infty$.
\end{thm}
Consequently, for all positive integers $n,d \geq 1$

\[
p_{2d}\bigl(\mathbb{R}[x_1,\ldots,x_n]\bigr)=
\begin{cases}
2, & (n,d)=(1,1),\\
\infty, & (n,d)\ne(1,1).
\end{cases}
\]

Besides the polynomials, we are interested in real algebraic curves over the reals. Let $C$ be geometrically integral affine curve over $\R$ with a smooth real point. For $d \geq 2$ Theorem \ref{main curves over R} shows that$p_{2d}(\R[C]) < \infty$ iff $C$ is virtually compact iff there exists $f \in \R[C]$ which is bounded and nonconstant. This gives a complete characterization of finiteness of higher Pythagoras numbers of coordinate rings of real algebraic curves over the reals. Removing the closed point defined by \(1+x^2\) from \(\mathbb{A}^1_{\R}\) preserves its real locus. For every \(d\ge2\), this changes the \(2d\)-Pythagoras number of its coordinate ring from infinity to a finite value.

Structure of the paper is as follows. Section 1 treats the univariate case. Next section contains various results concerning sums of higher powers in Dedekind domains. In Section 3 we study real algebraic curves, based on the results from Section 2. Section 4 contains applications of our results. We finish the paper with some open problems.

\section*{AI declaration}
Theorem \ref{p2d inf} was obtained by a (convergent) series of prompts to ChatGPT Astra 6.0. The original Fourier-analytic proof spanned across 14 pages. Then, Astra 6.2 (for academic researchers) simplified the main argument and reduced the proof to one page. It then generated the proof of Theorem \ref{main curves over R}, which was slightly extended later. The current version is a mixture of human and AI writing.
\section{Higher Pythagoras numbers of $K[x]$}

We adapt the constructions of \cite{cldr1982} and \cite{kv2023} to a single variable. For a ring $A$ and $a \in A$ we denote by $\ell_{2d,A}(a)$ the $2d$-length of $a$ i.e. the smallest number of $2d$th powers needed to represent $a$. For a polynomial $p = \sum_{j=0}^n a_jx^j \in \R[x]$, put $ ||p||_\infty=\max_{x \in [0,1]}\{|p(x)| \} $ and $||h||_{coeff} = \max_{j=0,1,\dots, n}\{|a_j| \}$. These are two different norms on the finitely dimensional space $\R[x]_{\leq n}$.

\begin{prop}\label{main prop}
    Let $d \geq 2$ be a positive integer and $F \in \R[x]$ be a polynomial of $2d$ length $k$ and degree $2dm$. Define $\Delta=\prod_{j=0}^{km}(x-j) $ and $G_t=\Delta^{2d}F+t^{2d}$. Then, there exists $\varepsilon >0$ such that the $2d$-length of $G_t$ is $k+1$ for $0 < t < \varepsilon$.
\end{prop}
\begin{proof}
    Assume by contrary that the $2d$-length of $G_t$ is at most $k$, for any sufficiently small $t$. We may write
    $G_t=\sum_{i=1}^k f_i^{2d}$, where some $f_i$ can be zero. As a consequence, we  may tend to zero with $t$ and obtain a sequence of polynomials, such that
    $$G_{t_n}=\Delta^{2d}F+t_n^{2d}=\sum_{i=1}^k h_{i,n}^{2d} $$
    and $t_n$ is a strictly decreasing sequence converging to zero. As we are working over a real field, each $h_{i,n}$ is of degree at most $m+km+1$.

For every $x \in [0,1]$ we have
$$ |h_{i,n}(x)|^{2d} \leq \sum_{j=1}^k|h_{j,n}(x)|^{2d}=\Delta^{2d}F(x)+t_n^{2d}$$
which gives the following inequality on norms
$$||h_{i,n}||_\infty^{2d} \leq ||\Delta^{2d}F+t_n^{2d} ||_\infty \leq ||\Delta^{2d}F||_\infty +t_1^{2d}. $$
As the norms $||h||_\infty $ and $||h||_{\text{coeff}}$ are equivalent on $\R[x]_{\leq m +km+1}$, we see that all the coefficients of $|h_{i,n}|$ are uniformly bounded, hence we may choose a converging subsequence.

Assume that $h_{i,n} \rightarrow h_i$ coefficientwise for all $i=1,2,\dots, k$. Then 
$$ \Delta^{2d}F=\sum_{i=1}^k h_i^{2d}$$
and each $h_i$ is divisible by $\Delta$. We may write $h_i=\Delta g_i$ and this gives a presentation $$ F=\sum_{i=1}^k g_i^{2d}
$$
where by minimality, each $g_i$ is nonzero and is of degree at most $m$. Since the degree of $\prod_{i=1}^k g_i$ is at most $km$ which is strictly smaller than the degree of $\Delta$, there exists $a \in \R$ such that $\Delta(a)=0$ and $g_i(a)\neq 0$ for all $i=1,2,\dots, k$. We will now compare derivatives at $a$.

First of all, the second derivative of $\Delta^{2d}F+t_n^{2d}$ vanishes at $a$ for every $n$. Hence the second derivative of $\sum_{i=1}^{k}h_{i,n}^{2d}$ has to vanish at $a$. Straightforward calculations, shows that this second derivative is equal to
\begin{equation}\label{eq h''}
    2d \left(\sum_{i=1}^kh_{i,n}^{2d-2} \left((2d-1)(h_{i,n}')^2 +h_{i,n}h_{i,n}''\right) \right)(a).
\end{equation} 
We know that $h_{i,n} \rightarrow \Delta g_i$, hence $h_{i,n}(a) \rightarrow 0$ and $h'_{i,n}(a) \rightarrow \Delta'(a)g_i(a)\neq 0$  as $n$ tends to infinity, while $h_{i,n}''$ is bounded. The inner parenthesis of the equation (\ref{eq h''}) tends to
$$  (2d-1) \Delta'(a)^2g_i(a)^2>0 $$
for $i=1,2,\dots, k$. Also, the values of $h_{i,n}^{2d-2}(a)$ are nonnegative, and at least one is nonzero since $\sum_{i=1}^k h_{i,n}^{2d}(a)=t_n^{2d}.$  Therefore, the second derivative of $\sum_{i=1}^{k}h_{i,n}^{2d}$ is nonzero for sufficiently large $n$. This contradiction finishes the proof.

\end{proof}

Having the above result we may easily prove the following:

\begin{thm}\label{p2d inf}

    Let $K$ be a formally real field and $d\geq 2$ be a positive integer. Then
    $$p_{2d}(K[x])=\infty.$$
\end{thm}

\begin{proof}
We can inductively construct a sequence of integral polynomials with prescribed length in $\R[x]$. Start with $F_1=1$. In order to obtain $F_{k+1}$ we take $\Delta$ as in Proposition \ref{main prop} and $t=\frac{1}{N}$ for a sufficiently large positive integer $N$. For some $N$, polynomial $\Delta_k^{2d}F_k+\frac{1}{N^{2d}}$ will have $2d$-length $k+1$. We then define 
$$ F_{k+1}=N^{2d}\left(\Delta_k^{2d}F_k+\frac{1}{N^{2d}}\right)=(N\Delta_k)^{2d}F_k+1.$$
It is clear, that if $F_k \in \Z[x] $ then $F_{k+1} \in \Z[x]$ and scaling by $N^{2d}$ cannot change its length in $\R[x]$. In this way, we have constructed a sequence of polynomials $(F_k)$ such that the $2d$-length of $F_k$ in $\R[x]$ is precisely $k$.

Consider now $F_k \in K[x]$, for a formally real field $K$. If the $2d$-length of $F_k$ is smaller than $k$ over $K[x]$, then it is smaller than $k$ over its real closure $R$. Such a condition is a first order statement with coefficients from $\Q$, hence by the Transfer Principle \cite[Proposition 5.2.3]{BCR} it has a solution over $R$ iff it has a solution over $\R$. No such solution over $\R$ exists, hence the length of $F_k$ over $K[x]$ is precisely $k$. This finishes the proof.
\end{proof}

\begin{remark}
  The above construction actually gives a family of polynomials $F_{2d,k} \in \Z[x]$  such that the $2d$-length of $F_{2d,k}$ is $k$ in $K[x]$ for every formally real field $K$.
\end{remark}

Together with the previous work of the author and Vill, this fully answers the problem posed by Choi, Dai, Lam and Reznick in 1982 \cite[Problem 8]{cldr1982}.

A direct consequence of Theorem \ref{p2d inf} is the following.

\begin{cor}
    Let $A$ be a ring which admits a unital homomorphism into a real field. Then $p_{2d}(A[x])=\infty$ for all $d \geq 2$.
\end{cor}

We continue this section with study of how substitution can preserve length in various cases.

\begin{lemma}\label{f(Nx) has the same length}
    Let \(k\) be a real closed field, let \(V\subset k[[X]]\) be a
finite-dimensional space, and let \(f\in k[t]\). If \(f(NX)\) is a sum
of \(m\) \(2d\)-th powers of elements of $V$ for arbitrarily large positive $N \in k$, then \(f\) is a sum of \(m\)
\(2d\)-th powers in \(k[t]\).
\end{lemma}

\begin{proof}
Take a basis \(v_1,\ldots,v_n\) of \(V\) such that the initial orders are
\(e_1<e_2<\cdots<e_n\) and
\[
  v_i=X^{e_i}+\sum_{k>e_i} a_{ik}X^k.
\]
Put \(J=\max\{\deg f,2d e_n\}\). We denote the truncation of \(v_i\)
at \(J\) by \(v_i^J(X)\). In the ring \(k[s,z]\), set
\[
  W_j(s,z)=\sum_{\nu=e_j}^{J}a_{j\nu}s^{\nu-e_j}z^\nu
          =s^{-e_j}v_j^J(sz).
\]
We have \(W_j(0,z)=z^{e_j}\). Let us substitute \(X=sz\) with \(s=1/N\)
and normalize the coefficients to get
\begin{equation}
  \begin{gathered}
    d_0^{2d} f(z)\equiv
      \sum_{i=1}^{m}\left(\sum_{j=1}^{n} d_{ij}W_j(s,z)\right)^{2d}
      \pmod{z^{J+1}}, \ \ \text{and} \ \  
    \max_{i,j}\bigl\{|d_0|,|d_{ij}|\bigr\}=1.
  \end{gathered}
  \tag{*}
\end{equation}


Define the semialgebraic set
\[
  S=\left\{(s,d_0,(d_{ij}))\in k^{mn+2}\ \middle|\
    \begin{gathered}
     0\le s\le 1,\ \ 
      (*)\text{ holds}
    \end{gathered}
  \right\}.
\]

$S$ is a bounded and closed semialgebraic set. Denote by \(Y\) its projection onto the \(s\)-axis. By \cite[Theorem 2.5.8]{BCR}, $Y$ is also closed. It contains arbitrarily small positive \(s\), hence it
contains zero. At \(s=0\) both sides have degree at most \(J\), so we
have a polynomial identity. If \(d_0=0\), then the right-hand side
vanishes, which contradicts the normalization and the fact that the
\(W_j(0,z)\) have different orders.
\end{proof}

\begin{prop}\label{f(Nu) plus filtration}
Let \(k\) be a real closed field and let \(A\) be a \(k\)-algebra.
Assume that a \(k\)-algebra map \(\rho\colon A\to k[[X]]\) sends
\(u\in A\) to \(X\). Assume that \(A=\bigcup_{n\ge 0}V_n\) has an
increasing filtration by finite-dimensional vector spaces such that
\(V_iV_j\subseteq V_{i+j}\) and
\begin{equation}
  \sum_i h_i^{2d}\in V_{2dn}
  \quad\Longrightarrow\quad h_i\in V_n\quad\text{for all }i.
  \tag{**}
\end{equation}
Then, for every \(f\in k[t]\) of finite $2d$-length one has
\[
  \ell_{2d,A}\bigl(f(Nu)\bigr)=\ell_{2d,k[t]}(f)
\]
for all sufficiently large \(N\in k\).

\end{prop}
\begin{proof}
    Let \(f\in k[t]\) be a nonzero polynomial which is a sum of $2d$th powers and put \(D=\deg f\). Choose \(n\)
such that \(1,u,\ldots,u^D\in V_{2dn}\). For every \(N\in k\),
\[
  f(Nu)=\sum_{j=0}^{D}a_jN^ju^j\in V_{2dn}.
\]
By \((**)\), if
\[
  f(Nu)=h_{1,N}^{2d}+\cdots+h_{m,N}^{2d},
\]
then \(h_{i,N}\in V_n\) for \(i=1,\ldots,m\). If such a presentation
exists for arbitrarily large \(N\), we may apply \(\rho\) with
\(\rho(u)=X\) and obtain
\[
  f(NX)=\rho(h_{1,N})^{2d}+\cdots+\rho(h_{m,N})^{2d}.
\]
The elements \(\rho(h_{i,N})\) may vary with \(N\), but they lie in
the fixed vector space \(W=\rho(V_n)\subset k[[X]]\).
Lemma \ref{f(Nx) has the same length} gives \(\ell_{2d,k[t]}(f)\le m\).


Now let \(r=\ell_{2d,k[t]}(f)<\infty\). Substituting \(T=Nu\) gives
\(\ell_{2d,A}(f(Nu))\le r\) for every \(N\). Suppose \(r\ge 2\).
If \(r-1\) \(2d\)-th powers sufficed for arbitrarily large \(N\),
this would imply \(r\le r-1\). Hence the set of such \(N\) is bounded
above and
\[
  \ell_{2d,A}\bigl(f(Nu)\bigr)=r
  \qquad\text{for all sufficiently large }N.
\]
\end{proof}

\section{Dedekind domains}
In this section we develop the theory of sums of higher even powers over a Dedekind domains. It is a basis for the results concerning coordinate rings of real algebraic curves.

For a commutative $\Q$-algebra \(R\), we define \(a\succeq b\) if \(a-b\) is a sum of
squares in \(R\). The preorder \(\Sigma_2(R)\) is Archimedean if each \(x\in R\) satisfies
\(-M\preceq x\preceq M\) for some positive integer $M>0$. Here, \(\Sigma_2(R)\) is the set of all sums of squares in $R$. For the properties of preorders see \cite[\S 4.2]{BCR}. For $d \geq 1$ we put $L_{2d}(p)=1+\binom{2p+2d-1}{2d}$. Our aim is to show the following.
\begin{prop}\label{Prop: upper bound p2d Dedekind}
    Let \(T\) be a Dedekind \(\mathbb{R}\)-domain with Archimedean preorder
\(\Sigma_2(T)\) and \(p=p_2(T)<\infty\). Let
\(T\subseteq B\subseteq\operatorname{Frac}(T)\), and let \(A\) be an
\(\mathbb{R}\)-subalgebra of \(B\). Suppose \(0\ne c\in T\) satisfies
\(cB\subseteq A\) and
\[
  D=\dim_{\mathbb R}\bigl(T/c^{2d}T\bigr)<\infty.
\]
Then
\[
  p_{2d}(A)\le D+2L_{2d}(p).
\]

\end{prop}
Before we move on to the proof, we need preliminary results.

\begin{lemma}\label{lemma bounded element}
Let \(R\) be a nonzero \(\mathbb{R}\)-algebra with \(p_2(R)=p<\infty\).
If \(h\in R\) and there exist two positive reals \(a<b\) such that
\(h-a\) and \(b-h\) are sums of squares in \(R\), then \(h\) is a sum
of at most \(L_{2d}(p)\) \(2d\)-th powers.

\begin{proof}
    Consider the unit sphere in \(2p\) variables,
\[
  X_1^2+\cdots+X_p^2+X_{p+1}^2+\cdots+X_{2p}^2=1,
\]
with
\[
  V=\sum_{i=1}^{p}X_i^2,\qquad W=\sum_{i=p+1}^{2p}X_i^2.
\]
The polynomial \(F=p+2dV\) is strictly positive on this sphere. By \cite[Corollary 4.6]{BerrWormanPositivePolynomials2001}, any such function is a sum of $2d$th powers, hence we obtain a representation
\[
  F=\sum_{j=1}^{m} H_j^{2d}.
\]
The number \(m\) may depend on \(p\) and \(2d\). First scale \(h,a,b\) so that \(a>p+2d\). On the interval \([a,b]\)
we can approximate \((t-p-d)^{1/(2d)}\) by a polynomial \(Q(t)\)
such that

\[
  -d<t-Q(t)^{2d}-p -d<d.
\]
which gives
\[
  p<t-Q(t)^{2d}<p+2d.
\]
Thus
\begin{equation}\label{w(t)}
  w(t)=\frac{t-Q(t)^{2d}-p}{2d},\qquad
  0<w(t)<1\quad\text{on }[a,b].
\end{equation}

Both \(w(h)\) and \(1-w(h)\) are sums of squares. Any real polynomial
positive on \([a,b]\), evaluated at \(h\), is a sum of squares.
Indeed, for a factor \(t-r\) with \(r<a\), we have
\[
  h-r=(h-a)+(a-r).
\]
If \(r>b\) is a root, then \(r-h=(r-b)+(b-h)\).
Again both expressions are sums of squares. We have
\[
  w(h)=\sum_{i=1}^{p}x_i^2,\qquad
  1-w(h)=\sum_{i=1}^{p}y_i^2.
\]


By (\ref{w(t)}) we get
\[
  \begin{aligned}
    h&=Q(h)^{2d}+p+2d\,w(h)\\
     &=Q(h)^{2d}
       +\sum_{j=1}^{m}H_j(x_1,\ldots,x_p,y_1,\ldots,y_p)^{2d}.
  \end{aligned}
\]
This gives the uniform bound \(1+m\).

For the explicit value of \(L_{2d}(p)\), put \(U=V+W\).
On the sphere \(F\) agrees with the homogeneous form
\[
  pU^d+2dVU^{d-1}
    =\sum_{i=1}^{p}\left(U^d+2dX_i^2U^{d-1}\right).
\]
By \cite[Lemma 2.1 (ii)]{EllisonWaringProblem2013}, each expression in parentheses is a sum of \(2d\)-th
powers of linear forms. By Carath\'eodory's theorem \cite[Proposition 2.3]{ReznickSumsOfEvenPowers1992}, the total number of
summands is bounded by \(\binom{2p+2d-1}{2d}\). One additional term
comes from \(Q(h)^{2d}\).
\end{proof}
\end{lemma}

\begin{lemma}\label{lemma: positive lower bound}
    Let \(R\) be a commutative $\Q$-algebra with identity. Assume that the preorder
\(\Sigma_2(R)\) is Archimedean. If \(w_1,\ldots,w_r\) generate the
unit ideal, then
\[
  \sum_i w_i^{2d}\succeq\varepsilon
  \qquad\text{for some }\varepsilon\in \Q_{>}0.
\]
\end{lemma}

\begin{proof}
    The elements \(w_i^d\) generate the unit ideal. If the ideal
\(J=(w_1^d,\ldots,w_r^d)\) were proper, then \(J\subseteq\mathfrak m\)
for some maximal ideal \(\mathfrak m\). Since \(\mathfrak m\) is prime,
\(w_i\in\mathfrak m\) for every \(i\), a contradiction.
We may write \(1=\sum_{i=1}^{r} b_i w_i^d\).
Take a positive integer \(M>0\) such that \(\sum_{i=1}^{r}b_i^2\preceq M\). Let $S=\sum_{i=1}^r w_i^{2d}$, and $B=\sum_{i=1}^r b_i^2$. 
Then we have the identity
\[
  M\sum_i w_i^{2d}-1=(M-B)S + BS- \left( \sum_{i=1}^r b_iw_i^{d}\right)^2
    =(M-B)S +\sum_{i<j}\left(b_iw_j^d-b_jw_i^d\right)^2.
\]
We see that $M-B$ and $S$ are both sums of squares, hence to finish the proof it is enough to take $\varepsilon = \frac{1}{M}$.
\end{proof}

\textit{Proof of Proposition 2.1}
Take a nonzero \(f\in A\) such that \(f=\sum_i u_i^{2d}\) with \(u_i\in A\).
Form the fractional \(T\)-ideals \(I=\sum_i Tu_i\) and \(J=cI\).
Both are nonzero, hence invertible, and \(J\subseteq cB\subseteq A\).


Put \(M=I^{2d}\), so that \(J^{2d}=c^{2d}M\). If \(c\) is a unit,
both \(M/J^{2d}\) and \(T/c^{2d}T\) are zero. Otherwise, write
\(cT=\prod_{i=1}^r \mathfrak p_i^{e_i}\) with distinct prime ideals
\(\mathfrak p_i\). Tensoring the Chinese remainder decomposition of
\(T/c^{2d}T\) with \(M\) gives
\[
  M/c^{2d}M \cong
  \bigoplus_{i=1}^r
  M_{\mathfrak p_i}/\mathfrak p_i^{2de_i}M_{\mathfrak p_i}.
\]
Since \(T_{\mathfrak p_i}\) is a discrete valuation ring, we may write
\(M_{\mathfrak p_i}=k_iT_{\mathfrak p_i}\) for some
\(k_i\in\operatorname{Frac}(T)^\times\). Dividing by \(k_i\)
identifies the \(i\)-th summand with
\(T_{\mathfrak p_i}/\mathfrak p_i^{2de_i}T_{\mathfrak p_i}
 \cong T/\mathfrak p_i^{2de_i}\).
Applying the Chinese remainder theorem again, we obtain
\[
  I^{2d}/J^{2d}\cong T/c^{2d}T
  \qquad\text{as \(T\)-modules}.
\]
In particular, \(\dim_{\mathbb R}(I^{2d}/J^{2d})=D\).

Consider the image \([f]\) of \(f\) in \(I^{2d}/J^{2d}\). It is a
sum of vectors \([u_i^{2d}]\). By Carath\'eodory's theorem \cite[Propositon 2.3]{ReznickSumsOfEvenPowers1992},
we may find \(g\) which is a sum of at most \(D\) \(2d\)-th powers
such that \(f-g\in J^{2d}\). If $D=0$ then $g=0$.

Since \(T\) is a Dedekind domain, $J$ is $2$-generated, i.e. \(J=(x_1,x_2)\) for some
\(x_1,x_2\in J\). It may happen that $J$ is principal, then the construction simplifies and we take $x_2=0$. This implies (by \cite{GilmerOnACondition1968}) that \(J^{2d}=(x_1^{2d},x_2^{2d})\).
Hence we have
\[
  f=g+a_1x_1^{2d}+a_2x_2^{2d}.
\]
The problem is that \(a_1,a_2 \in A\) can be negative. We will modify those coefficients so that we can apply Lemma \ref{lemma bounded element}.

Choose generators \(z_1,z_2\) of \(I^{-1}\) (if $I$ is principal, we take $z_2=0$ and the whole constructions simplifies) and define
\[
  v=\delta\left(z_1^{2d}+z_2^{2d}\right),\qquad
  \theta=1-v\left(x_1^{2d}+x_2^{2d}\right).
\]
The positive real number \(\delta\) will be specified later.
As \(x_j\in cI=J\), we have \(z_kx_j\in cT\). Therefore
\[
  v\left(x_1^{2d}+x_2^{2d}\right)
    =\delta\sum_{1\le k,j\le 2}(z_kx_j)^{2d}\in c^{2d}T.
\]

By the Archimedean property, we may take \(\delta>0\) such that
\[
  \tfrac12\preceq\theta\preceq 1
  \qquad\text{and}\qquad
  \theta\in 1+c^{2d}T\subseteq A.
\]
The products \(z_ku_i\) generate \(II^{-1}=T\). By the previous lemma,
we get
\[
  vf=\delta\sum_{k,i}(z_ku_i)^{2d}\succeq\varepsilon.
\]
By the definition of \(\theta\), we get
\[
  (1-\theta)f=vf\left(x_1^{2d}+x_2^{2d}\right).
\]
Multiplying by \(\sum_{k=0}^{n-1}\theta^k\), we get
\[
  f=\theta^n f
    +vf\left(x_1^{2d}+x_2^{2d}\right)\sum_{k=0}^{n-1}\theta^k.
\]
Substituting \(f=g+a_1x_1^{2d}+a_2x_2^{2d}\) into the above identity,
we obtain
\[
  f=\theta^n g+d_1x_1^{2d}+d_2x_2^{2d},\qquad
  d_j=\theta^n a_j+vf\sum_{k=0}^{n-1}\theta^k.
\]
Since \(vf\succeq\varepsilon\), we may take \(n\) to be a positive
multiple of \(2d\) such that \(a_j+nvf\succeq 1\). Additionally, since
\(\theta^k\succeq\theta^{k+1}\), we obtain
\[
  d_j\succeq\theta^n(a_j+nvf)\succeq\theta^n
     \succeq\left(\tfrac12\right)^n.
\]
By the Archimedean property we get upper bounds for \(d_1\) and \(d_2\).
Lemma \ref{lemma bounded element} represents
it by at most \(L_{2d}(p)\) \(2d\)-th powers in \(T\). Multiplication of
their bases by \(x_j\) puts them in \(x_jT\subseteq J\subseteq A\).
As \(\theta^{n/q}\in A\), the term \(\theta^ng\) contributes at most \(D\)
further powers in \(A\). This proves \(p_{2d}(A)\le D+2L_{2d}(p)\).

\qed

\begin{cor}\label{cor:compact-real-model}
Let $T$ be a normal affine $\mathbb R$-domain of dimension one
such that the preorder $\Sigma_2(T)$ is Archimedean.
Let $T\subseteq B\subseteq\operatorname{Frac}(T)$, and let $A$
be an $\mathbb R$-subalgebra of $B$. Suppose that there exists
$0\neq a\in A$ such that $aB\subseteq A$.
Then $p_{2d}(A)$ and $p_{2d}(B)$ are finite for every integer
$d\geq 1$.
\end{cor}

\begin{proof}
The ring $T$ is Dedekind, and $p_2(T)<\infty$ by
\cite[Theorem~2.7]{cldr1982}. Since $a\in\operatorname{Frac}(T)$,
we may choose $0\neq s\in T$ such that $c=sa\in T$.
As $s\in B$, we have
\[
    cB=a(sB)\subseteq aB\subseteq A.
\]
For every $d\geq 1$, the quotient $T/c^{2d}T$ is finite-dimensional
over $\mathbb R$, since it is either zero or a zero-dimensional
affine $\mathbb R$-algebra. The preceding proposition now gives
$p_{2d}(A)<\infty$. Applying it with $A=B$ and $c=1$ also gives
$p_{2d}(B)<\infty$.
\end{proof}

\section{Coordinate rings of real algebraic curves}

In this section we will study sums of $2d$th powers on irreducible real algebraic curves. To state results more easily, we will adopt scheme language following \cite{Hartshorne1977} and \cite[Section 4]{ScheidererSumsOfSquaresOnRealAlgebraicCurves2003}

 Let $A=\R[C]$ be a geometrically integral affine curve with fraction field $F$. Denote by $B=\R[\widetilde{C}]$ its normalization and $X$ for the smooth projective model of $C$ with the fraction field $F$. Let $C_{\infty}=X\setminus \widetilde{C}$ be points at infinity. Equivalently, these are the discrete valuation rings $\OO_P$ of $F$ such that $A \nsubseteq \OO_P$. Point at infinity is real if its residue field is real. By $C(\R)$ we denote the set of real points of $C$.
 We say that $C$ is a virtually compact curve if it posses a nonreal point at infinity, equivalently, $C(\R)$ can be seen as an open subcurve of an affine curve $C'$ with $C'(\R)$ compact. This is precisely \cite[Lemma and Definition 4.8]{ScheidererSumsOfSquaresOnRealAlgebraicCurves2003}. 

Before we state the main result, let us reformulate Corollary \ref{cor:compact-real-model} into a geometric setting.

\begin{cor}\label{cor:compact-real-model 2}
Let $D$ be a nonsingular integral affine curve over $\mathbb R$ such
that $D(\mathbb R)$ is nonempty and compact. Put $T=\mathbb R[D]$,
let $T\subseteq B\subseteq\operatorname{Frac}(T)$, and let $A$ be
an $\mathbb R$-subalgebra of $B$. Suppose that $aB\subseteq A$
for some nonzero $a\in A$. Then $p_{2d}(A)$ and $p_{2d}(B)$ are
finite for every integer $d\geq 1$.
\end{cor}
\begin{proof}
 
The coordinate ring \(T=\mathbb R[D]\) is a normal affine domain of
dimension one. Given \(h\in T\), choose \(M>\max_{D(\mathbb R)}|h|\).
The functions \(M+h\) and \(M-h\) are positive on \(D(\mathbb R)\), and
hence are sums of squares in \(T\) by the compact nonsingular curve case
of Plaumann \cite[Corollary 3.6]{Plaumann2010SumOfSquares}. Thus \(\Sigma_2(T)\) is Archimedean,
and Corollary~2.4 applies.

\end{proof}

Having the necessary preliminary definitions we may state the main result this section.

 \begin{thm}\label{main curves over R}
     Let $A=\R[C]$ be a geometrically integral  affine curve with a smooth real point and normalization $B$. Let $d  \geq 2$ be a positive integer. Then the following conditions are equivalent:

     \begin{itemize}
         \item[i)] $p_{2d}(\R[C]) =\infty$.
         \item[ii)] Every point at infinity of $C$ is real.
         \item[iii)] $C$ is not virtually compact.
         \item[iv)] Every $f\in \R[C]$ bounded on $C(\R)$ is constant.
     \end{itemize}

     If there exists a nonreal point at infinity, then the $p_{2d}(A)$ and $p_{2d}(B)$ are simultaneously finite for any $d\geq 1$.
 \end{thm}

\begin{proof}

Since \(C\) is irreducible, the equivalence of \textup{(ii)}, \textup{(iii)},
and \textup{(iv)} follows directly from Plaumann
\cite[Lemma~1.12(3), Remark~1.13 and Definition~1.14]{Plaumann2010SumOfSquares}.

$(i)\implies (ii)$. Let $C_\infty^{nr}$ be the set of nonreal points at the infinity. Assume it is non empty. Then the curve $D=X\setminus S_{nr}$ is a nonsingular real affine curve with $D(\R)=X(\R)$ nonempty and compact. Its coordinate ring  $T=\R[D]$ is normal and consists of elements of $B$ which bounded on $\widetilde{C}(\R)$ \cite[Lemma 1.12(2) and Remark 1.13]{Plaumann2010SumOfSquares}. The inclusion $\widetilde{C}\subset D$ gives $T \subset B \subset \mathrm{Frac}(T)$. Since $B$ is a finite $A$-module, a common denominator for its generators gives $0 \neq c \in A$ such that $cB \subset A$. Corollary \ref{cor:compact-real-model 2} yields $p_{2d}(A)<\infty$ for every $d \geq 2$. 

$(iv)\implies (i)$. Suppose every element of \(A\) bounded on
\(C(\mathbb R)\) is constant.

Choose generators \(x_1,\ldots,x_s\) of \(A\) as an \(\mathbb R\)-algebra
and put \(w=1+x_1^2+\cdots+x_s^2\). For \(n\ge 0\), set
\[
  V_n=\left\{h\in A : \frac{h}{w^n}
              \text{ is bounded on } C(\mathbb R)\right\}.
\]
Since \(w\ge 1\) and \(\lvert x_i\rvert\le w\) on \(C(\mathbb R)\),
the spaces \(V_n\) form an increasing, exhaustive, multiplicative
filtration of \(A\).

To see that each \(V_n\) is finite-dimensional, observe that
\[
  V_n\cap w^n A=\mathbb R w^n.
\]
Indeed, if \(w^n b\in V_n\) with \(b\in A\), then \(b\) is bounded on
\(C(\mathbb R)\), hence constant. Thus reduction modulo \(w^n A\) gives
an injection
\[
  V_n/\mathbb R w^n \ \hookrightarrow\ A/w^n A.
\]
For \(n\ge 1\), the right-hand side is finite-dimensional over \(\mathbb R\),
since \(A\) is a one-dimensional affine domain and \(w^n\ne 0\).
Also \(V_0=\mathbb R\).

Now suppose \(\sum_i h_i^{2d}\in V_{2dn}\). Since \(2d\) is even, at every real
point we have
\[
  0\le \left|\frac{h_j}{w^n}\right|^{2d}
    \le \frac{\sum_i h_i^{2d}}{w^{2dn}}.
\]
The right-hand side is bounded, so \(h_j\in V_n\) for every \(j\).
This verifies the filtration hypothesis of Proposition \ref{f(Nu) plus filtration}. Finally, choose \(u\in A\) vanishing to order one at a nonsingular real
point of \(C\). Expansion in the local parameter \(u\) gives an
\(\mathbb R\)-algebra map \(A\to\mathbb R[[z]]\) sending \(u\) to \(z\).
Proposition \ref{f(Nu) plus filtration} therefore gives, for each
sum \(f\) of \(2d\)-th powers in \(\mathbb R[t]\),
\[
  \ell_{2d,A}\bigl(f(Nu)\bigr)=\ell_{2d,\mathbb R[t]}(f)
  \qquad\text{for all sufficiently large }N>0.
\]
By the Theorem \ref{p2d inf} the lengths on the right are
arbitrarily large. Hence \(p_{2d}(A)=\infty\).

\end{proof}

\begin{remark}
    If $k$ is a real closed field and $C$ is a geometrically integral affine curve with a smooth real point over $k$ then $p_2(k[C])  < \infty$ by \cite{cldr1982}.
\end{remark}

We  may now ask, what happens over fields other than the real numbers.

\begin{remark}
    Let $k$ be a real closed field and $C$ be a geometrically integral affine curve with a smooth real point over $k$. Then the equivalence of $(ii)$, $(iii)$ and $(iv)$ still holds and follow directly from \cite{Plaumann2010SumOfSquares}. Besides that, with the same proof we have the implication $(iii) \implies (i)$.
\end{remark}

\begin{remark}
    
    If $k$ is an Archimedean real closed field, then the implication $(i) \implies (ii)$ still holds with the same proof, as the appropriate preorder will still be Archimedean.
\end{remark}

    \subsection{A non Archimedean circle}

Let $K$ be a non Archimidean real closed field. We will show that the implication $(i) \implies (ii)$ is false already for a circle. Clearly, over any real field $K$ a circle has a nonreal point at the infinity.

\begin{prop}
Let \(K\) be a non-Archimedean real closed field and let
\(A=K[x,y]/(x^2+y^2-1)\). Then \(p_{2d}(A)=\infty\) for every \(d\ge 2\).
\end{prop}

\begin{proof}
 Let \(\mathcal O\) be the ring of elements of \(K\) bounded
in absolute value by some positive integer, let \(\mathfrak m\) be its
maximal ideal of infinitesimals, and write
\(\kappa=\mathcal O/\mathfrak m\) for its ordered residue field.
Choose \(0<\varepsilon\in\mathfrak m\) and set
\[
  u=\frac{1-x}{2\varepsilon^2},\qquad
  t=\frac{y}{2\varepsilon},\qquad A_0=\mathcal O[u,t]\subset A.
\]
This invertible change of coordinates turns the circle equation into
\(t^2=u-\varepsilon^2u^2\). Since the relation is monic in \(t\), the
monomials \(u^j,tu^j\) for \(j\ge 0\) form a \(K\)-basis of \(A\) and
an \(\mathcal O\)-basis of \(A_0\). The relation of the circle reduces to \(t^2=u\),
giving a surjective ring homomorphism
\[
  \pi\colon A_0\twoheadrightarrow\kappa[T],\qquad
  c\longmapsto\bar c\ (c\in\mathcal O),\quad
  u\longmapsto T^2,\quad t\longmapsto T,
\]
where \(T\) is an indeterminate. The basis elements map to the distinct
monomials \(T^{2j},T^{2j+1}\), so \(\ker\pi=\mathfrak m A_0\).
Since \(\pi(\varepsilon)=0\) and \(\varepsilon\) is a unit in \(A\),
this specialization does not extend to \(A\). This gives trivially \(p_{2d}(\kappa[T])\le p_{2d}(A_0)\).

To prove \(p_{2d}(A_0)\le p_{2d}(A)\), suppose
\(f=\sum_{i=1}^s h_i^{2d}\in A_0\) with \(h_i\in A\). If some \(h_i\notin A_0\),
let \(M\) be the largest absolute value of all coefficients of the \(h_i\)
in the basis above. Then \(M^{-1}\in\mathfrak m\) and \(g_i=h_i/M\in A_0\)
for every \(i\). At least one \(g_i\) has a coefficient \(1\) or \(-1\),
so \(\pi(g_i)\ne 0\). Applying \(\pi\) to \(f/M^{2d}=\sum g_i^{2d}\) gives
\(\sum\pi(g_i)^{2d}=0\). This is impossible in \(\kappa[T]\), since \(2d\)
is even and the nonzero terms of highest degree have positive leading
coefficients. Hence all \(h_i\) belong to \(A_0\). Every sum of \(2d\)th
powers in \(A_0\) therefore has the same length in \(A_0\) and in \(A\).

We have shown that \(p_{2d}(\kappa[T])\le p_{2d}(A_0) \leq p_{2d}(A) \),
but the leftmost value is infinite by Theorem \ref{p2d inf}.

\end{proof}

\section{Applications}
Here, we will list all the most important implications of our results.

\begin{cor}
    Let $C$ be as in Theorem \ref{main curves over R}. Let $d  \geq 2$ be a positive integer $u \in \R[C]$ be a non constant function. Then the powers of the function $1+u^{2d}$ are a uniform denominators, in the following sense; let $f \in \R[C]$ be a sum of $2d$-th powers. Then there exists a positive integer $N$ such that $(1+u^{2d})^N f $ is a sum of a bounded number of $2d$th elements of $\R[C]$.
\end{cor}
    \begin{proof}
        This is a direct consequence of the above theorem.  For $h=1+u^{2d}$ consider the ring $\R[C][h^{-1}]$. It is a coordinate ring of an affine curve, with a nonconstant bounded function, hence, it has finite $2d$-th Pythagoras number.
    \end{proof}

\begin{remark}
    If we specialize this to the case of $\R[x]$ then, using Proposition \ref{Prop: upper bound p2d Dedekind} we get the following. Let $f \in \R[x]$ be a sum of $2d$th powers, then there exists a positive integer $N$ such that $(1+x^{2d})^Nf$ is a sum of at most $2\left(1 + \binom{2d+3}{2d} \right) $ $2d$th powers of polynomials.
\end{remark}

\begin{proof}
    Let \[
T=\left\{
    \frac{P(x)}{(1+x^{2d})^m}
    \;\middle|\;
    m\in\mathbb{Z}_{\ge 0},\quad
    P\in\mathbb{R}[x],\quad
    \deg P\le 2dm
\right\}.
\]
and $A=\R[x,(1+x^{2d})^{-1}]$. We then have $T \subset A \subset \mathrm{Frac}(T)$ and we may use Proposition \ref{Prop: upper bound p2d Dedekind} with $c=1$.
\end{proof}
 This is result in spirit of Scheiderer \cite[Corollary 3.12]{ScheidererSoSOnRealAlgebraicSurfaces2006}, who proved similar result for squares for ternary forms  yet our version is stronger that it gives a control over the number of summands. Here, we may even take $1+x^2$ instead of $1+x^{2d}$.

\begin{prop}
    Let $C$ be as in Theorem \ref{main curves over R}. Assume $C$ has only real points at infinity. Then the following inequality holds
    $$\sup_{\mathfrak{p}\in \mathrm{Spec}{\R[C]}} p_{2d}(\R[C]_\mathfrak{p}) < \infty $$
    even though $p_{2d}(\R[C])=\infty$.
\end{prop}
\begin{proof}
Let $u \in \R[C]$ be a nonconstant function. Take the functions $1+u^{2d}$ and $2+u^{2d}$. Let $L = \max \{p_{2d}(\R[C,(1+u^{2d})^{-1}]),p_{2d}(\R[C,(2+u^{2d})^{-1}]) \}$. Let now $\mathfrak{p}$ be a prime ideal of $\R[C]$. Since $2+u^2-(1+u^2)=1$ at most one of this functions is in $\mathfrak{p}$. Hence, since localization can only decrease Pythagoras number, we get
$$ L \geq p_{2d}(\R[C]_\mathfrak{p}$$
    for any prime ideal $\mathfrak{p}$.
\end{proof}

\begin{cor}
   Let $(R,\mathfrak{m})$ be a regular local ring of dimension at least 2 with a formally real residue field.  Then $p_{2d}(R)=\infty$ for $d\geq 2$.
\end{cor}
\begin{proof}
    This follows from Theorem \ref{p2d inf} and the use of homogenous Pythagoras number as in \cite{cldr1982}.
\end{proof}

Author studied the even Pythagoras numbers of the coordinate rings of real algebraic surfaces in \cite{bk2024, kgb2026} and the $2$-Pythagoras number of rings of regular functions in \cite{kowalczyk2025}. For a real algebraic set $X \subset K^n$  over a formally real field $K$, we denote its coordinate ring as $K[X]$ and its ring of regular functions (\cite{kowalczyk2025}) as $\OO(X)$. Here, we dont use the scheme theoretic point of view as in Section 3. In this setting we obtain the following

\begin{cor}
    Let $X \subset K^n$ be an irreducible real algebraic set of dimension at least $2$ over a formally real field $K$. Then $p_{2d}(K[X])=p_{2d}(\OO(X))=\infty$, provided that $d\geq 2$.
\end{cor}
\begin{proof}
    Let $x_0$ be a nonsingular point of $X$, and $\mathfrak{m}_{x_0}$ its maximal ideal. Since the local ring $\OO(X)_{\mathfrak{m}_{x_0}}$ is a localization of $\OO(X)$ which is a localization of $K[X]$ we get a chain of inequalities
$$p_{2d}(\OO(X)_{\mathfrak{m}_{x_0}}) \leq p_{2d}(\OO(X)) \leq p_{2d}(K[X]).  $$
    By the previous corollary $p_{2d}(\OO(X)_{\mathfrak{m}_{x_0}}) =\infty$ for $d\geq 2$.
\end{proof}

In 1982 Becker \cite{becker1982} showed that if $K$ is a formally real field then $p_2(K) < \infty \iff p_{2d}(K)<\infty\ \text{for all}\  d \iff p_{2d}(K)<\infty \ \text{for some} \ d$.

\begin{cor}
    No such generalization of Beckers theorem exists for a general ring $A$. Not even with the assumption that $ 1 + \sum A^2 \subset A^*$.
\end{cor}
\begin{proof}

Theorem \ref{p2d inf} and \(p_2(\R[x])=2\) already disprove \cite[Conjecture 5.2]{kv2023}. The failure persists under the additional assumption \(1+\Sigma_2(A)\subseteq A^\times\). Indeed, take \(A=\mathcal O(\R^2)\). Every element of \(1+\Sigma_2(A)\) is nowhere zero and hence a unit. Moreover \(p_2(A)=4\) by  \cite[Corollary 3.5]{kowalczyk2025} and \(p_{2d}(A)=\infty\) for all \(d\ge2\) by Corollary 4.5.
\end{proof}

Banecki and the author \cite{bk2023} bounded lengths of sums of even powers of regulous functions from below using homogeneous forms. Theorem \ref{p2d inf} gives the following consequence in the plane.

\begin{cor}
    Let $k\geq 1$ be a positive integer. Then the rings of $k$-regulous functions satisfy 

    $$ \lim_{k\rightarrow \infty} p_{2d}(\RR^k(\R^2)) =  \infty.
    $$
\end{cor}

\section{Further discussion}
We finish the paper with further remarks which may stimulate future work which concerns the sums of $2d$th powers.

\begin{prob}
    Determine the growth rate of $2d$-Pythagoras numbers of the space $K[x]_{\leq 2dk}$, i.e. for polynomials with bounded degree.
\end{prob}

We suggest two more problems.
\begin{prob} Given \(d\ge2\) and \(0\ne F\in\Sigma_{2d}(\R[x])\), find an explicit \(\varepsilon(F,d)>0\) such that the conclusion of Proposition \ref{main prop} holds for every \(t\) with \(0<t<\varepsilon(F,d)\).
\end{prob}

\begin{prob}
    Let $k$ be a formally real field and $C$ be a geometrically integral affine curve over $k$ with a smooth point over $k$. Determine conditions for $p_{2d}(k[C]) < \infty$ to hold.
\end{prob}
Proposition 3.6 shows that a nonreal point at infinity alone does not ensure finiteness over a non-Archimedean real closed field.

\bibliographystyle{plain}
\bibliography{refs.bib}

\begin{small}

\vspace{5pt}

\noindent
Tomasz Kowalczyk

\noindent
Institute of Mathematics

\noindent
Faculty of Mathematics and Computer Science

\noindent
Jagiellonian University

\noindent
ul. Łojasiewicza 6, 30-348 Kraków, Poland

\noindent
e-mail: tomek.kowalczyk@uj.edu.pl

\end{small}

\end{document}